\documentclass[11pt,reqno,a4paper]{amsart}
\usepackage[T1]{fontenc}
\usepackage{amsmath,amssymb,amsthm,mathtools}
\usepackage[margin=28mm]{geometry}
\usepackage[hidelinks]{hyperref}
\usepackage{xurl}
\usepackage{todonotes}

\numberwithin{equation}{section}
\newtheorem{theorem}{Theorem}[section]
\newtheorem{lemma}[theorem]{Lemma}
\newtheorem{fact}[theorem]{Fact}
\newtheorem{proposition}[theorem]{Proposition}
\newtheorem{corollary}[theorem]{Corollary}

\theoremstyle{definition}

\theoremstyle{remark}

\newcommand{\tr}{\operatorname{tr}}

\DeclareMathOperator{\Ad}{Ad}

\newcommand{\dminus}{ 
\buildrel\textstyle\ .\over{\hbox{ 
\vrule height3pt depth0pt width0pt}{\smash-} 
}}

\title
{Fullness of II$_1$ factors is preserved under ultraproducts}
\date{}

\begin{document}

\author{Hiroshi Ando}
\address{Department of Mathematics and Informatics, Chiba University, 1-33 Yayoi-cho, Inage, Chiba
263-8522, Japan}
\email{hiroando@math.s.chiba-u.ac.jp}
\thanks{Ando was partially supported by 
Japan Society for the Promotion of Sciences (JSPS) KAKENHI	25K07024}
\author{Isaac Goldbring}
\address{Department of Mathematics\\University of California, Irvine, 340 Rowland Hall (Bldg.\# 400),
Irvine, CA 92697-3875}
\email{isaac@math.uci.edu}
\urladdr{http://www.math.uci.edu/~isaac}

\begin{abstract}
We show that there is a universal constant $\epsilon>0$ (one may take
$\epsilon=10^{-4}$) such that a II$_1$ factor $M$ has property Gamma if and
only if, for every three contractions $x_1,x_2,x_3\in M$, there is a
projection $p\in M$ of trace $1/2$ with $\max_{i=1,2,3}\|[x_i,p]\|_2<\epsilon$. In other words, in Dixmier's characterization of property Gamma,
it suffices to test three elements at a single fixed tolerance. Consequently,
the class of full II$_1$ factors is axiomatizable in continuous logic,
indeed by a single sentence relative to the theory of II$_1$ factors,
answering a question of Farah, Hart and Sherman; equivalently, every
ultraproduct of full II$_1$ factors is full, settling a problem of
Kunnawalkam Elayavalli. The proof combines Connes' spectral gap
characterization of fullness with quantum expanders and a probabilistic
argument, using random permutations and random signs, that packs an
arbitrarily large spectral gap family into a single contraction with
constants independent of its size.
\end{abstract}

\maketitle

\section{Introduction}

Property Gamma was introduced by Murray and von Neumann in \cite{murray1943rings} as a way to distinguish the hyperfinite II$_1$ factor $R$ from the free group factor $L(\mathbb{F}_2)$.  Dixmier's formulation of property Gamma reads as follows:  a II$_1$ factor $M$ has property Gamma if and only if:  for any finite number of contractions $x_1,\ldots,x_n\in M_1$ and any $\epsilon>0$, there is a projection $p\in M$ with $\tr(p)=1/2$ such that $\max_{1\leq i\leq n}\|[x_i,p]\|_2<\epsilon$.  As a result, it is clear that this property is an axiomatizable property of II$_1$ factors, a fact first noted by Farah, Hart, and Sherman in \cite[Subsection 3.2.2]{farah2014model}.  Immediately after observing this fact, the authors ask whether or not the class of II$_1$ factors without property Gamma also form an axiomatizable class (see \cite[Question 3.5]{farah2014model}).  In this paper, we answer this question affirmatively by proving the following result:  

\begin{theorem}\label{thm:main}
There is $\epsilon>0$ sufficiently small such that, for all II$_1$ factors $M$, we have:  $M$ has property Gamma if and only if, for each $x_1,x_2,x_3\in M_1$, there is a projection $p$ with $\tr(p)=1/2$ such that $\max_{1\leq i\leq 3}\|[x_i,p]\|_2< \epsilon$.
\end{theorem}

As a byproduct of the proof, we will see that $\epsilon=10^{-4}$ is small enough to make the conclusion of Theorem \ref{thm:main} true.  Consequently, in Dixmier's formulation of having property Gamma, it suffices to consider only the case $n=3$ and $\epsilon=10^{-4}$.  

\begin{corollary}Let $\varepsilon>0$ be as in the statement of Theorem~\ref{thm:main}.
Let $\sigma$ be the sentence $\inf_{x_1,x_2,x_3}\sup_{p\in P_{1/2}}(\epsilon \dminus \max_{1\leq i\leq 3}\|[x_i,p]\|_2)$, where the $x_i$'s range over the operator norm unit ball and $P_{1/2}$ denotes the definable set of projections of trace $1/2$.  Then a II$_1$ factor $M$ does not have property Gamma if and only if $\sigma^M=0$.  Consequently, the set of II$_1$ factors without property Gamma is axiomatizable.
\end{corollary}

Since the axiomatizability of the class of II$_1$ factors without property Gamma is equivalent to the closure of this class under ultraproducts, we obtain the following, settling \cite[Problem 15]{elayavalli202550}:

\begin{corollary}
The class of II$_1$ factors without property Gamma is closed under ultraproducts.
\end{corollary}

A factor $M$ is \emph{full} in the sense of Connes
(see \cite[Section 3]{Connes74almostperiodic}) if the group $\operatorname{Inn}(M)$ of inner automorphisms of $M$ 
is closed in $\operatorname{Aut}(M)$ in the $u$-topology.
For II$_1$ factors, Connes showed that fullness is equivalent to the absence of
property Gamma. For this reason, II$_1$ factors without property Gamma are also referred to as full II$_1$ factors;
in the remainder of the paper, we will use this terminology.

It is clear that the conclusion of Theorem \ref{thm:main} holds if and only if it holds for all separable II$_1$ factors (using Downward L\"owenheim-Skolem and the axiomatizability of property Gamma).  Consequently, \emph{in the remainder of this note, we assume that all II$_1$ factors are separable.} 

We remark that we will prove a generalization of the main theorem to the non-tracial setting in a forthcoming updated version of the manuscript.

\section*{Declaration of AI Usage}

The results obtained in this paper were obtained through conversations with ChatGPT Astra 6.2 in the middle of November.  The presentation in this paper is due to the authors and every effort has been made to make the ideas behind the proofs as intuitive and understandable as possible.

\section{Sketch of the proof}

In this section, we sketch the proof of Theorem \ref{thm:main} with an emphasis on working backwards in an effort to try to explain how one might have come upon the solution in the first place.

The starting point is Connes' spectral gap reformulation of being full \cite{connes1976classification}:

\begin{fact}\label{fact:connes}
A II$_1$ factor $M$ is full if and only if there are finitely many unitaries $u_1,\ldots,u_k\in M$ and $\kappa>0$ such that, for all $y\in M$, we have
$$\sum_{i=1}^k \|[u_i,y]\|_2^2\geq \kappa\|y-\tr(y)\cdot 1\|_2^2.$$
\end{fact}
A priori, both the number of unitaries and the spectral gap
constant depend on the factor $M$; it is this lack of uniformity that prevents us from using Fact \ref{fact:connes} directly to axiomatize the class of full II$_1$ factors.

The starting point of the proof of Theorem \ref{thm:main} is to massage the previous fact into a more manageable form.  It is quite probable that this reformulation is known to experts, but since we could not find it in the literature, we include a proof here for the sake of the reader:

\begin{proposition}\label{prop:full}
The II$_1$ factor $M$ is full if and only if there are unitaries $w_1,\ldots,w_m$ of $M$ such that, for all $y\in M$, we have
$$\frac{1}{m}\sum_{i=1}^m \|[w_i,y]\|_2^2\geq \|y-\tr(y)\|_2^2.$$ 
\end{proposition}

\begin{proof}
The ``if'' direction follows immediately from Fact \ref{fact:connes}.  We now prove the ``only if'' direction and suppose that $M$ is full.  For a unitary $u\in M$, write $\Ad u(\xi)=u\xi u^*$. Let $u_1,\ldots,u_k\in M$ be unitaries as in Fact \ref{fact:connes}.  Define the operator $T$ on $L^2(M)$ by
\[
  T=\tfrac12 I+\tfrac{1}{4k}\textstyle\sum_{j=1}^{k}\bigl(\Ad u_j+\Ad u_j^*\bigr).
\]
Then $0\le T\le I$ and $$\langle (I-T)\xi,\xi\rangle=\tfrac{1}{4k}\textstyle\sum_j\|{[u_j,\xi]}\|_2^2.$$
For $\kappa>0$ as in Fact \ref{fact:connes}, we have that $T\le 1-\kappa/4k$ on
  $L^2(M)\ominus\mathbb{C}1$. Together with $T\ge0$, it follows that $\lVert T^n\rVert\le(1-\kappa/4k)^n\le\tfrac12$ there
  for $n$ sufficiently large.  Note that $T^n=\frac1m\sum_{i=1}^m\Ad w_i$ with $m=(4k)^n$ and each $w_i$ a
  product of at most $4k$ many $u_j^{\pm1}$.  It follows that, for $y\in M$ with $\tr(y)=0$, we have
  $\frac1m\sum_i\|{[w_i,y]}\|_2^2=2\|{y}\|_2^2-2\,\mathrm{Re}\langle T^ny,y\rangle\ge\|{y}\|_2^2$.  The conclusion of the proposition follows by applying the previous sentence to arbitrary $y\in M$ by subtracting its trace.
\end{proof}

Note that the number $m$ depends on the full factor $M$ (as it is calculated from the number of unitaries and the spectral gap constant appearing in Fact \ref{fact:connes}).

We can now begin with the proof of Theorem \ref{thm:main}.  Suppose $\epsilon>0$ is sufficiently small and yet, towards a contradiction, that Theorem \ref{thm:main} is false as witnessed by some full II$_1$ factor $M$. Let $w_1,\ldots,w_m\in M$ be unitaries as in Proposition \ref{prop:full}.  How could we use the unitaries $w_1,\ldots,w_m$ in connection with the contradiction assumption?  One idea would be to combine the unitaries $w_1,\ldots,w_m$ into a single contraction $C$ in such a way that, if $p$ is the projection of trace $1/2$ yielded by the contradiction assumption, then the small value $\|[C,p]\|_2^2$ is close to $\frac{1}{m}\sum_{i=1}^m\|[w_i,p]\|_2^2$, which is at least $1/4$, yielding a contradiction.  Since we are taking squares of $2$-norms, one thought might be to consider $W:=\frac{1}{\sqrt{m}}\sum_{i=1}^m w_i$.  Of course, $W$ is not a contraction, so one might be tempted to consider $C:=W/\|W\|$ and apply the contradiction assumption to $C$ (and some other mystery pair of contractions).  However, $\|[W,p]\|_2=\|W\|\|[C,p]\|_2$; given that $\|W\|$ could be on the order of $\sqrt{m}$, we obtain that $\|[W,p]\|_2$ need not be small, so even if $\|[W,p]\|_2^2$ was somehow related to $\frac{1}{m}\sum_{i=1}^m \|[w_i,p]\|_2^2$, there is not an obvious contradiction (recalling that $\epsilon$ is to be fixed ahead of time, independent of $m$).

Thus, obtaining the contraction simply by normalizing is not a good idea.  Instead, we should ``truncate'' $W$.  More precisely, fixing some truncation bound $R$ (to be determined later) and considering the polar decomposition $W=U|W|$ of $W$, set $W':=U\min(|W|,R)$ and $C:=W'/R$.  As we will see later, $\|W-W'\|_2^2\leq \tr(|W|^4)/R^2$; for this to be of any use, it seems that we need $\tr(|W|^4)$ to be bounded by some quantity that is not too big and is independent of $m$, which need not necessarily be true of $W$.  However, one can use a probabilistic argument to show that there is a choice of signs $\delta_i\in \{\pm 1\}$ such that, redefining $W:=\frac{1}{\sqrt{m}}\sum_{i=1}^m \delta_i w_i$, we indeed have that $\tr(|W|^4)\leq 12$ and thus $\|W-W'\|_2^2\leq 12/R^2$, which is indeed small if $R$ is big enough.  (We will see later that $R=64$ is a suitable choice.)  Consequently, if $\|[W,p]\|_2^2$ were close to $\frac{1}{m}\sum_{i=1}^m \|[w_i,p]\|_2^2$, then the same would be true of $\|[W',p]\|_2$.

That being said, it is not at all clear that $\|[W,p]\|_2^2$ is close to $\frac{1}{m}\sum_{i=1}^m \|[w_i,p]\|_2^2$.  To remedy this, it seems that one needs some sort of application of the Pythagorean theorem.  To bring orthogonality into the picture, let us consider a unital matrix subalgebra $D=M_d(\mathbb C)\subseteq M$ and let $e_a$ denote its minimal diagonal projections.  We then have that $w=\sum_{a,b}e_awe_b$ and the ``blocks'' $e_awe_b$ are indeed orthogonal.  For each $i=1,\ldots,m$, suppose we have found disjoint sets of positions $P_i$ and set $B_i:=\sum_{(a,b)\in P_i}e_aw_ie_b$, so that the $B_i$'s are indeed orthogonal.  We could then consider $B:=\frac{1}{\sqrt{m}}\sum_{i=1}^m \delta_iB_i$.  We would want the following things to happen:
\begin{enumerate}
  \item $\|[B,p]\|_2^2=\frac{1}{m}\sum_{i=1}^m \|[B_i,p]\|_2^2$.
    \item $\frac{1}{m}\sum_{i=1}^m \|[w_i,p]\|_2^2\approx \frac{1}{m}\sum_{i=1}^m\|[B_i,p]\|_2^2$.
    \item $\|W-B\|_2$ is small.
\end{enumerate}
If we could arrange for these three items to hold, then $$\frac{1}{m}\sum_{i=1}^m \|[w_i,p]\|_2^2\approx \|[W',p]\|_2^2=R^2\|[C,p]\|_2^2\leq R^2\epsilon^2.$$ 
We would thus obtain a contradiction.

The issue with item (1) is that $p$ does not necessarily commute with $D$, so taking commutators could destroy the block structure being used.  One could replace $p$ by $y:=E_{D'\cap M}(p)$ \emph{if} one knew that $\|p-y\|_2$ was small.  This can indeed be arranged using the following quantum expander result of Hastings \cite{hastings2007random}; note that Hastings' result is about matrix algebras, but extends easily to the setting of the fact using that $M\cong D\otimes (D'\cap M)$.

\begin{fact}
If $D\cong M_d(\mathbb{C})\subseteq M$ is a unital $*$-subalgebra, then for $d$ sufficiently large, there are unitaries $s_D,t_D\in D$ such that, for all $x\in M$, one has $$\|x-E_{D'\cap M}(x)\|_2^2\leq 2(\|[x,s_D]\|_2^2+\|[x,t_D]\|_2^2).$$ 
\end{fact}

 So, if $p$ was originally chosen so that $\|[p,s_D]\|_2,\|[p,t_D]\|_2\leq \epsilon$ (recall we have two more contractions to use in our contradiction assumption), then indeed $\|p-y\|_2$ is small; replacing $p$ by $y$ above, we then have that $\frac{1}{m}\sum_{i=1}^m \|[w_i,y]\|_2^2\gtrsim \frac{1}{4}$ and that (1) holds.

It remains to arrange (2) and (3).  It turns out that it suffices to arrange for (2) as (3) will follow if we take it into account when we are performing the probabilistic argument to determine a suitable choice of sign sequence $(\delta_i)_{i=1}^m$.  We can ensure that (2) holds if we can ensure that each $\|w_i-B_i\|_2$ is small.  Now $w_i-B_i=\sum_{(a,b)\notin P_i}e_aw_ie_b$.  It is not a priori obvious how we could choose the sets $P_i$ so that we could control this difference in any reasonable way given that we know very little about the sequence $w_1,\ldots,w_m$.  The trick is to build $D$ in such a way that it has ``dimensions'' devoted to interacting nicely with the $w_i$'s.  In other words, we start with a matrix subalgebra $D_0\subseteq M$ big enough for the spectral gap phenomena to appear.  Use the contradiction assumption and the spectral gap argument from the previous paragraph to obtain some element $y_1\in D_0'\cap M$ that is then an almost projection of trace $1/2$ which almost commutes with $w_1$; by functional calculus and further adjusting, we can perturb $y_1$ slightly to obtain an actual projection $q_1\in D_0'\cap M$ of trace $1/2$ which almost commutes with $w_1$; $q_1$ and $1-q_1$ are then the minimal projections of a copy of $M_2(\mathbb{C})$ in $D_0'\cap M$ with $\|[q_1,w_1]\|_2$ small.  

We repeat this argument for each $w_i$ and, in fact, as we will see, we repeat it $L$ times for each $w_i$ for some $L$ to be determined.  Now for each of these new projections $q_{i,l}$, one can show that $\|[w_i,q_{i,l}]\|_2^2=\sum\{\|e_aw_ie_b\|_2^2 \ : \ a_{i,l}\not=b_{i,l}\}$.  In other words, if we let $\mu_i(a,b)=\|e_aw_ie_b\|_2^2$, then $\mu_i$ is a probability distribution on positions and we have that the $\mu_i$-average value of the Hamming distance of the positions ``attending'' to $w_i$ is a small fraction of $L$.  A Markov inequality argument thus implies that a $\mu_i$-large set $A_i$ of indices satisfies $d_H(a^{(i)},b^{(i)})\leq L/4$; it is important to note that the measure of $A_i^c$ is small in a way that is independent of $m$.  If one na\"ively attempts to disjointify the sets $A_i$, obtaining the sequence $P_i:=A_i\setminus \bigcup_{j\not=i}A_j$, then $$\|w_i-B_i\|_2^2=\mu_i(P_i^c)\leq \mu_i(A_i^c)+\sum_{j\not=i}\mu_i(A_j).$$  The first summand is small by the above Markov argument; however, there is no guarantee that the second term is small.  To fix this, one does a probabilistic argument to show that some shuffling of the rows avoids this problem; it is here that the choice of $L$ is made to ensure that the second term is small.

\section{Proof of the main theorem in detail}

We now prove Theorem \ref{thm:main} in detail.  Fix $\epsilon>0$ sufficiently small (to be determined later) and suppose, towards a contradiction, that there is a full II$_1$ factor $M$ for which, given any triple $x_1,x_2,x_3\in M_1$, there is a projection $p$ with $\tr(p)=1/2$ such that $\max_i \|[x_i,p]\|_2\leq \epsilon$.  Let $w_1,\ldots,w_m\in M$ be the unitaries appearing in the conclusion of Proposition \ref{prop:full}.

\subsection{The matrix algebra $D$ and the probability distributions $\mu_i$}

\begin{lemma}\label{lem:bitbuilding}
Suppose that $D\cong M_d(\mathbb C)\subseteq M$ is a matrix subalgebra with $d$ sufficiently large.  Fix $i\in \{1,\ldots,m\}$.  Then there is a projection $q\in D'\cap M$ such that $\tr(q)=1/2$ and such that $\|[w_i,q]\|_2<13\epsilon$.
\end{lemma}

\begin{proof}
Apply the contradiction assumption to the triple $(s_D,t_D,w_i)$, obtaining a projection $p$ with $\tr(p)=1/2$.  By the definition of $s_D,t_D$, we have that $\|p-E_{D'\cap M}(p)\|_2^2\leq 4\epsilon^2$. Set $y:=E_{D'\cap M}(p)$.  By a standard functional calculus argument, there is a projection $q_0\in D'\cap M$ such that $\|p-q_0\|_2^2\leq 2\|p-y\|_2^2\leq 8\epsilon^2$.  Since $|\tr(q_0)-1/2|\leq \|q_0-p\|_2^2$ and $D'\cap M$ is diffuse, we can find $q\in D'\cap M$ with $\tr(q)=1/2$ and such that $\|q-q_0\|_2^2\leq 8\epsilon^2$.  It remains to note that
$$\|[w_i,q]\|_2\leq \|[w_i,p]\|_2+2\|p-q\|_2\leq (1+8\sqrt{2})\epsilon<13\epsilon,$$ as desired.
\end{proof}

Fix $L\geq 1$ sufficiently large, to be determined later.  Fix a matrix subalgebra $D_0\cong M_{d_0}\subseteq M$ with $d_0$ sufficiently large.  Iterate Lemma \ref{lem:bitbuilding}, starting with $D=D_0$, $L$ times for each $i\in \{1,\ldots,m\}$, where at each stage, one replaces the current $D$ by $D\otimes M_2(\mathbb{C})$, with the minimal diagonal projections of the copy of $M_2(\mathbb{C})$ in $D'\cap M$ given by $q$ and $1-q$, with $q$ is as in the conclusion of the lemma.  For $i\in \{1,\ldots,m\}$ and $l\in \{1,\ldots,L\}$, let $q_{i,l}$ denote the projection obtained by applying the lemma to $w_i$ for the $l^{\text{th}}$ time.  Set $D:=D_0\otimes M_2(\mathbb{C})\otimes\cdots\otimes M_2(\mathbb{C})$, where there are $mL$ many copies of $M_2(\mathbb{C})$ appearing in the above tensor product.  Consequently, $D\cong M_d(\mathbb{C})$, where $d:=d_0\cdot 2^{mL}$.  Let $f_1,\ldots,f_{d_0}$ denote the minimal diagonal projections of $D_0$.  Then the minimal diagonal projections of $D$ are of the form $e_a:=f_{a_0}\prod_{i,l}q_{i,l}^{(a_{i,l})}$, indexed by labels $a=(a_0;(a_{i,l})_{(i,l)})$, with $a_0\in \{1,\ldots,d_0\}$ and $a_{i,l}\in\{0,1\}$; here $q^{(1)}=q$ and $q^{(0)}:=1-q$.  Write $a^{(i)}=(a_{i,1},\ldots,a_{i,L})\in \{0,1\}^L$.  It follows that $q_{i,l}=\sum\{e_a \ : \ a_{i,l}=1\}$.

For $x\in M$, we have $x=\sum_{(a,b)}e_axe_b$; note that the ``blocks'' $e_axe_b$ are pairwise orthogonal and so $\|x\|^2_2=\sum_{(a,b)}\|e_axe_b\|_2^2$.

For $i\in\{1,\ldots,m\}$, set $\mu_i(a,b):=\|e_aw_ie_b\|_2^2$.  From the previous paragraph, we have that each $\mu_i$ is a probability distribution on the set of block positions.

\subsection{Finding the good sets $A_i$}
\begin{lemma}
For all $i\in \{1,\ldots, m\}$, $l\in \{1,\ldots,L\}$, and $w\in M$, we have $$\|[q_{i,l},w]\|_2^2=\sum\{\|e_awe_b\|_2^2 \ : \ a_{i,l}\not=b_{i,l}\}.$$
\end{lemma}

\begin{proof}
Set $q:=q_{i,l}$ and $Q:=\{a \ : \ a_{i,l}=1\}$.  Then $q=\sum_{a\in Q}e_a$.  It follows that
$$[q,w]=qw(1-q)-(1-q)wq=\sum_{a\in Q,b\notin Q}e_awe_b-\sum_{a\notin Q,b\in Q}e_awe_b.$$  The result now follows from orthogonality.
\end{proof}

In particular, for each $i\in \{1,\ldots,m\}$ and $l\in \{1,\ldots,L\}$, we have that $$\mu_i(\{(a,b) \ : \ a_{i,l}\not=b_{i,l}\})=\|[q_{i,l},w_i]\|_2^2<(13\epsilon)^2.$$  Letting $d_H$ denote the (unnormalized) Hamming distance on $\{0,1\}^L$, we have that
$$\sum_{a,b}\mu_i(a,b)d_H(a^{(i)},b^{(i)})=\sum_{l=1}^L \mu_i(\{(a,b) \ : \ a_{i,l}\not=b_{i,l})<L(13\epsilon)^2.$$

In other words, setting $X_i$ to be the random variable given by $d_H(a^{(i)},b^{(i)})$, the above says that $\mathbb E_{\mu_i}(X_i)<L(13\epsilon)^2$.  By Markov's inequality, for any $\alpha>0$, setting $$A_{i,\alpha}:=\{(a,b) \ : \ d_H(a^{(i)},b^{(i)})\leq \alpha L\},$$ we have that $\mu_i(A_{i,\alpha}^c)\leq \frac{L(13\epsilon)^2}{\alpha L}=\frac{1}{\alpha}(13\epsilon)^2$.  In what follows, we only need $\alpha<1/2$ and so, for simplicity, we set $\alpha:=1/4$ and $A_i:=A_{i,1/4}$, so $\mu_i(A_i^c)\leq 4(13\epsilon)^2$.  

\subsection{Shuffling the good sets around}  As mentioned in the previous section, if we na\"ively disjointify the sets $A_i$, we will end up having little control over the ``collision sets''.  Thus, we will have to randomly permute the rows of our matrix.  Let $e_{a,b}$ denote the matrix units of $D$ (so that $e_a=e_{a,a}$).  Given a permutation $\pi$ of the labels, define $v_\pi:=\sum_a e_{\pi(a),a}$, which is easily seen to be a unitary in $D$.  The following lemma is routine and left to the reader:

\begin{lemma}

\

\begin{enumerate}
    \item For a label $a$, we have $v_\pi e_a v_\pi^*=e_{\pi(a)}$.
    \item For every $x\in M$ and all labels $a,b$, we have $e_{\pi(a)}v_\pi xe_b=e_{\pi(a),a}(e_axe_b)$, and thus $\|e_{\pi(a)}(v_\pi x)e_b\|_2=\|e_axe_b\|_2$.
    \item For every $x\in M$ and $y\in D'\cap M$, we have $[v_\pi x,y]=v_\pi[x,y]$, and thus $\|[v_\pi x,y]\|_2=\|[x,y]\|_2$.
\end{enumerate}
\end{lemma}

Fix permutations $\pi_1,\ldots,\pi_m$ of the labels and set $v_i:=v_{\pi_i}$ and $V_i:=v_iw_i$.  We immediately have the following:
\begin{itemize}
    \item $V_i$ is a unitary and $\|[V_i,y]\|_2=\|[w_i,y]\|_2$ for all $y\in D'\cap M$.
    \item For each $i\in \{1,\ldots m\}$, set $\nu_i(a,b):=\|e_a V_i e_b\|_2^2$.  Then $\nu_i(a,b)=\mu_i(\pi_i^{-1}(a),b)$.
    \item For each $i\in \{1,\ldots,m\}$, set $A_i':=\{(\pi_i(a),b) \ : \ (a,b)\in A_i\}$.  Then $$\nu_i((A_i')^c)=\mu_i(A_i^c)\leq 4(13\epsilon)^2.$$
\end{itemize}

Set $P_i:=A_i'\setminus \bigcup_{j\not=i}A_j'$ and $B_i:=\sum_{(a,b)\in P_i}e_aV_ie_b$.  Then
$$\|V_i-B_i\|_2^2\leq \nu_i((A_i')^c)+\sum_{j\not=i} \nu_i(A_j')\leq 4(13\epsilon)^2+\sum_{j\not=i} \nu_i(A_j').$$
Now these calculations have been for a fixed choice of permutations.  We would like to show that, for $L$ sufficiently large, some choice of permutations leads to the second term on the right being small (say no more than another $(13\epsilon)^2$); to do so, we actually show that the expected value of the second term, over independent, uniformly random chosen permutations, is small.

\begin{lemma}
For $i\not=j$, $\mathbb E[\nu_i(A_j')]=2^{-L}\sum_{k=0}^{\lfloor L/4\rfloor} \binom{L}{k}$.
\end{lemma}

\begin{proof}
We first condition on a given permutation $\pi_i$ so that $\nu_i$ is a fixed probability distribution.  Fix a pair $(a,b)$; we have that $(a,b)\in A_j'$ precisely when $(\pi_j^{-1}(a),b)\in A_j$; since $\pi_j^{-1}(a)$ is uniformly distributed over all labels, we have that
$$\mathbb P((a,b)\in A_j')=\frac{|\{a' \ : \ (a',b)\in A_j\}|}{d}=2^{-L}\sum_{k=0}^{\lfloor L/4\rfloor} \binom{L}{k}.$$
Letting $\mathbf{1}[(a,b)\in A_j']$ denote the characteristic function of the set of $(a,b)$ with $(a,b)\in A_j'$, we have that $\nu_i(A_j')=\sum_{(a,b)}\nu_i(a,b)\mathbf{1}[(a,b)\in A_j']$, and thus $$\mathbb E[\nu_i(A_j')|\pi_i]=\sum_{(a,b)}\nu_i(a,b)\mathbb P((a,b)\in A_j')=2^{-L}\sum_{k=0}^{\lfloor L/4\rfloor} \binom{L}{k}.$$

By the law of total expectation, we have that $\mathbb E[\nu_i(A_j')]$ is the average of $\mathbb E[\nu_i(A_j')|\pi_i]$, yielding the desired result. 
\end{proof}

As a result we have, that $$\mathbb E\|V_i-B_i\|_2^2\leq 4(13\epsilon)^2+(m-1)\cdot 2^{-L}\sum_{k=0}^{\lfloor L/4\rfloor} \binom{L}{k}<5(13\epsilon)^2$$ if $L$ is sufficiently large.  It follows that 
$$\mathbb E\left[\frac{1}{m}\sum_{i=1}^m \|V_i-B_i\|_2^2\right]<5(13\epsilon)^2.$$
Consequently, we may fix permutations $\pi_i$ such that $$r:=(\frac{1}{m}\sum_{i=1}^m \|V_i-B_i\|_2^2)^{1/2}<13\sqrt{5}\epsilon.$$

\subsection{Choosing the signs}

Choose random signs $\delta_i\in \{\pm 1\}$ with equal probability and set $S:=\frac{1}{\sqrt{m}}\sum_{i=1}^m \delta_iV_i$ and $B:=\frac{1}{\sqrt{m}}\sum_{i=1}^m \delta_iB_i$.  In the following lemmas, we view $\|S-B\|_2^2$ and $\tr(|S|^4)$ as random variables.

\begin{lemma}
$\mathbb{E} \|S-B\|_2^2=r^2$.
\end{lemma}

\begin{proof}
We have 
$$\mathbb{E} \|S-B\|_2^2=\frac{1}{m}\sum_{i,j}\mathbb{E}(\delta_i\delta_j)\tr((V_i-B_i)^*(V_j-B_j))=\frac{1}{m}\sum_i \|V_i-B_i\|_2^2=r^2,$$ using that $\mathbb{E}(\delta_i\delta_j)=\mathbb E(\delta_i)\mathbb E(\delta_j)=0$ for $i\not=j$ while $\mathbb{E}(\delta_i^2)=\mathbb E(1)=1$.
\end{proof}

\begin{lemma}
$\mathbb{E}(\tr(|S|^4))\leq 3$.
\end{lemma}

\begin{proof}
This is the $p=4$ case of the noncommutative Khintchine inequality
(see \cite[Theorem~5]{Buchholz05}). We include the direct fourth-moment
calculation for the convenience of the reader.
We have that $\tr(|S|^4)=\frac{1}{m^2}\sum_{i,j,k,l} \delta_i\delta_j\delta_k\delta_l\tr(V_i^*V_jV_k^*V_l)$.  By the same logic as in the previous lemma, $\mathbb{E}(\delta_i\delta_j\delta_k\delta_l)=0$ unless one of the following three situations happen:
\begin{itemize}
    \item $i=j$ and $k=l$;
    \item $i=k$ and $j=l$;
    \item $i=l$ and $j=k$.
\end{itemize}
In any of these cases, $\mathbb{E}(\delta_i\delta_j\delta_k\delta_l)=1$ and $|\tr(V_i^*V_jV_k^*V_l)|\leq 1$ since $V_i^*V_jV_k^*V_l$ is a unitary.  Since there are $3m^2-2m$ distinct such cases, we have
$$\mathbb E(\tr(|S|^4))\leq \frac{3m^2-2m}{m^2}\leq 3,$$
yielding the desired inequality.
\end{proof}

Using the previous two lemmas and Markov's inequality, we see that $$\mathbb{P}(\|S-B\|_2^2> 4r^2)\leq 1/4$$ and $$\mathbb{P}(\tr(|S|^4)> 12)\leq 1/4,$$ whence we have $$\mathbb{P}(\|S-B\|_2^2\leq 4r^2 \text{ and }\tr(|S|^4)\leq 12)\geq 1/2.$$
We may thus choose signs $\delta_i$ such that $\|S-B\|_2\leq 2r$ and $\tr(|S|^4)\leq 12$.

\begin{lemma}
If $y\in D'\cap M$, then $\|[B,y]\|_2^2=\frac{1}{m}\sum_{i=1}^m \|[B_i,y]\|_2^2$.    
\end{lemma}

\begin{proof}
For labels $a,b$ and $x\in M$, we have that $[e_axe_b,y]=e_a[x,y]e_b$.  Consequently, the elements $[B_i,y]$ remain orthogonal and the result follows.
\end{proof}

Let $S=U|S|$ be the polar decomposition of $S$, noting that $U$ is unitary since $M$ is finite.  Fix $R\geq 1$ and set $C=U\min(|S|,R)$, so $\|C\|\leq R$.

\begin{lemma}
$\|S-C\|_2\leq \sqrt{12}/R$.
\end{lemma}

\begin{proof}
We have that
$$\|S-C\|_2^2=\|U(|S|-\min(|S|,R))\|_2^2=\tr((|S|-\min(|S|,R))^2)=\tr(\max(|S|-R,0)^2)\leq \tr(|S|^4)/R^2,$$
where the last step used functional calculus and the inequality $(\max(t-R,0))^2\leq t^4/R^2$, valid for $t\geq 0$.
\end{proof}

\subsection{Finishing the proof}

We apply the contradiction assumption one more time to the triple $(s_D,t_D,C/R)$, obtaining a projection $p\in M$ with $\tr(p)=1/2$ such that $\|[s_D,p]\|_2,\|[t_D,p]\|_2,\|[C/R,p]\|_2\leq \epsilon$.  Set $y:=E_{D'\cap M}(p)$, so that $0\leq y\leq 1$, $\tr(y)=1/2$, $\|p-y\|_2\leq 2\epsilon$.  Note also that
$$\|[C,y]\|_2= R\|[C/R,y]\|_2\leq R\|[C/R,p]\|_2+R\|[C/R,y-p]\|_2\leq R\epsilon +R(4\epsilon)=5R\epsilon.$$

We now have
\begin{alignat}{2}
\left(\frac{1}{m}\sum_{i=1}^m\|[w_i,y]\|_2^2\right)^{1/2}&=\left(\frac{1}{m}\sum_{i=1}^m \|[V_i,y]\|_2^2\right)^{1/2}\notag\\ \notag
    &\leq \left(\frac{1}{m}\sum_{i=1}^m (\|[B_i,y]\|_2+\|[V_i-B_i,y]\|_2)^2\right)^{1/2}\notag\\
    &\leq \left(\frac{1}{m}\sum_{i=1}^m \|[B_i,y]\|_2^2\right)^{1/2}+\left(\frac{1}{m}\sum_{i=1}^m \|[V_i-B_i,y]\|_2^2\right)^{1/2}\notag \\
    &\leq \|[B,y]\|_2+2r\notag \\
    &\leq \|[C,y]\|_2+2\|B-S\|_2+2\|C-S\|_2+2r\notag \\
    &\leq 5R\epsilon+2(2r)+2\sqrt{12}/R+2r\notag \\
    &\leq 5R\epsilon+78\sqrt{5}\epsilon+2\sqrt{12}/{R}.\notag
\end{alignat}
It is clear that fixing some reasonable value of $R$, say $R=64$, and taking $\epsilon$ very small, this last value is fairly close to $2\sqrt{12}/64\approx 0.108$.  In fact, taking $R=64$ and $\epsilon=10^{-4}$, the last quantity can be bounded above by $0.16$.   On the other hand, we have
$$\left(\frac{1}{m}\sum_{i=1}^m\|[w_i,y]\|_2^2\right)^{1/2}\geq \|y-1/2\|_2\geq \|p-1/2\|_2-\|p-y\|_2\geq 1/2-2\epsilon=0.4998.$$
This contradiction completes the proof of Theorem \ref{thm:main}.

\bibliographystyle{plainurl}
\bibliography{reference}

@article {Buchholz05,
    AUTHOR = {Buchholz, Artur},
     TITLE = {Optimal constants in {K}hintchine type inequalities for
              fermions, {R}ademachers and {$q$}-{G}aussian operators},
   JOURNAL = {Bull. Pol. Acad. Sci. Math.},
  FJOURNAL = {Bulletin of the Polish Academy of Sciences. Mathematics},
    VOLUME = {53},
      YEAR = {2005},
    NUMBER = {3},
     PAGES = {315--321},
      ISSN = {0239-7269,1732-8985},
   MRCLASS = {46L53 (46L52)},
  MRNUMBER = {2213610},
MRREVIEWER = {Narcisse\ Randrianantoanina},
       DOI = {10.4064/ba53-3-9},
       URL = {https://doi.org/10.4064/ba53-3-9},
}

@article {Connes74almostperiodic,
    AUTHOR = {Connes, A.},
     TITLE = {Almost periodic states and factors of type {${\rm
              III}\sb{1}$}},
   JOURNAL = {J. Functional Analysis},
  FJOURNAL = {Journal of Functional Analysis},
    VOLUME = {16},
      YEAR = {1974},
     PAGES = {415--445},
      ISSN = {0022-1236},
   MRCLASS = {46L10},
  MRNUMBER = {358374},
MRREVIEWER = {E.\ St\o rmer},
       DOI = {10.1016/0022-1236(74)90059-7},
       URL = {https://doi.org/10.1016/0022-1236(74)90059-7},
}

@article{murray1943rings,
  title={On rings of operators. {IV}},
  author={Murray, Francis J and von Neumann, John},
  journal={Annals of Mathematics},
  volume={44},
  number={4},
  pages={716--808},
  year={1943},
  publisher={JSTOR}
}

@article{elayavalli202550,
  title={50 Open Problems: Ultraproduct {II}$_1$ factors},
  author={Kunnawalkam Elayavalli, Srivatsav},
  journal={arXiv preprint arXiv:2511.20377},
  year={2025}
}

@article{connes1976classification,
  title={Classification of injective factors cases {II}$_1$, {II}$_\infty$, {III}$_\lambda$, $\lambda\ne 1$},
  author={Connes, Alain},
  journal={Annals of Mathematics},
  volume={104},
  number={1},
  pages={73--115},
  year={1976},
  publisher={JSTOR}
}

@article {hastings2007random,
    AUTHOR = {Hastings, M. B.},
     TITLE = {Random unitaries give quantum expanders},
   JOURNAL = {Phys. Rev. A (3)},
  FJOURNAL = {Physical Review. A. Third Series},
    VOLUME = {76},
      YEAR = {2007},
    NUMBER = {3},
     PAGES = {032315, 11},
      ISSN = {1050-2947,1094-1622},
   MRCLASS = {81S99 (81P99)},
  MRNUMBER = {2486279},
       DOI = {10.1103/PhysRevA.76.032315},
       URL = {https://doi.org/10.1103/PhysRevA.76.032315},
}

@article{farah2014model,
  title={Model theory of operator algebras {III}: elementary equivalence and {II}$_1$ factors},
  author={Farah, Ilijas and Hart, Bradd and Sherman, David},
  journal={Bulletin of the London Mathematical Society},
  volume={46},
  number={3},
  pages={609--628},
  year={2014},
  publisher={Oxford University Press}
}
\end{document}